\documentclass{article}
\usepackage[T1]{fontenc}
\usepackage[sc,osf]{mathpazo}
\usepackage{amsmath}
\usepackage{amssymb}
\usepackage{latexsym}
\usepackage{amsthm}
\usepackage{mathrsfs} 
\usepackage{wasysym}
\usepackage{fancyhdr}
\usepackage{amsfonts}
\usepackage{amssymb}
\usepackage{epsfig}
\usepackage{epstopdf}
\usepackage[normalem]{ulem}
\usepackage{eucal}
\usepackage{tikz}
\usepackage{hyperref}
\usepackage{algorithm}
\usepackage{algpseudocode}
\usepackage{subcaption}
\usetikzlibrary{calc,decorations.pathmorphing,decorations.text}
\usetikzlibrary{arrows.meta,decorations.markings}
\usetikzlibrary{shapes.geometric}
\tikzstyle{uStyle}=[shape = circle, minimum size = 5pt, inner sep = 2.2pt,
outer sep = 0pt, fill=black, semithick, draw]
\tikzstyle{lStyle}=[shape = circle, minimum size = 5pt, inner sep = 0.5pt, 
outer sep = 0pt, font=\footnotesize]
\tikzstyle{vlStyle}=[shape = circle, minimum size = 4pt, inner sep = 1.0pt, 
outer sep = 0pt, draw, fill=white, semithick, font=\footnotesize]

\theoremstyle{plain}
\newtheorem{thm}{Thm}[section]

\newtheorem{claim}{Claim}[section]
\newtheorem{theorem}[thm]{Theorem}
\newtheorem{lemma}[thm]{Lemma}
\newtheorem{corollary}[thm]{Corollary}
\newtheorem{proposition}[thm]{Proposition}

\newtheorem{conjecture}[thm]{Conjecture}
\newtheorem{problem}[thm]{Problem}

\newtheorem{definition}[thm]{Definition}

\newcommand{\JCTB}{J. Combin. Theory Ser. B}

\newcommand{\ARS}{Ars Combin.}
\newcommand{\SIAMDM}{SIAM J. Discrete Math.}

\newcommand{\CJM}{Canad. J. Math.}

\newcommand{\EJC}{European J. Combin.}
\newcommand{\AUS}{Austral. J. Combin.}

\usepackage{bm}

\usepackage[nameinlink]{cleveref}

\newtheorem{innercustomgeneric}{\customgenericname}
\providecommand{\customgenericname}{}
\newcommand{\newcustomtheorem}[2]{%
	\newenvironment{#1}[1]
	{%
		\renewcommand\customgenericname{#2}%
		\renewcommand\theinnercustomgeneric{##1}%
		\innercustomgeneric
	}
	{\endinnercustomgeneric}
}

\newcustomtheorem{customtheorem}{Theorem}
\newcustomtheorem{customlemma}{Lemma}

\newenvironment{proof*}{\noindent \emph{Proof.}}{\hfill$\Diamond$}

\renewcommand{\pod}[1]{\allowbreak\mathchoice
	{\if@display \mkern 0mu\else \mkern 0mu\fi (#1)}
	{\if@display \mkern 0mu\else \mkern 0mu\fi (#1)}
	{\mkern 1mu(\mathrm{mod}\mkern 4mu #1)}
	{\mkern 0mu(#1)}
}

\usepackage[color=green!30]{todonotes}

\usepackage{caption}
\usetikzlibrary{matrix}
\usetikzlibrary{decorations.markings}
\tikzstyle{vertex}=[circle, draw, fill=black!50,
inner sep=0pt, minimum width=4pt]
\tikzset{->-/.style={decoration={
			markings,
			mark=at position .5 with {\arrow{>}}},postaction={decorate}}}

\tikzstyle{bigblue}=[color=blue, very thick, >=stealth]
\tikzstyle{lightblue}=[color=blue, thin, >=stealth]

\tikzstyle{bigred}=[color=red, very thick, >=stealth]
\tikzstyle{lightred}=[color=red, thin, >=stealth]

\tikzstyle{biggreen}=[color=black!30!green, very thick, >=stealth]
\tikzstyle{lightgreen}=[color=black!30!green,  thin, >=stealth]

\def\S{\mathbb{S}}

\usepackage{amsmath, amssymb, array, booktabs, caption}

\newcolumntype{M}[1]{>{\centering\arraybackslash}m{#1}}

\title{Unit $p$-norm vector flows, integer flows and circular flows}

\author{
	Zishan Fu\thanks{Department of Mathematical Sciences and Center for Computational \& Data Science, Middle Tennessee State University, Murfreesboro, TN 37132, USA. Email: \texttt{zf2p@mtmail.mtsu.edu}}, \ 
	Rong Luo\thanks{Department of Mathematics, West Virginia University, Morgantown, WV 26505, USA. Email: \texttt{rluo@mail.wvu.edu}}, \
	Lin Tian\thanks{Department of Mathematical Sciences and Center for Computational \& Data Science, Middle Tennessee State University, Murfreesboro, TN 37132, USA. Email: \texttt{lt5b@mtmail.mtsu.edu}} \
	\ and \ 
	Dong Ye\thanks{Department of Mathematical Sciences and Center for Computational \& Data Science, Middle Tennessee State University, Murfreesboro, TN 37132, USA. Email: \texttt{dong.ye@mtsu.edu}}
}
\date{}

\begin{document}
\maketitle

\mbox{}
%\vspace{-1.5cm}
\begin{abstract}
We study unit vector flows with respect to arbitrary $p$-norms and their relationship with $H$-coloring, integer flows and circular flows. 
We show that strong $H$-colorings preserve the existence of $\S_p^d$-flows and that every cubic graph with a strong Petersen-coloring admits an $\S_p^d$-flow for every integer $d\ge 2$ and every
$p\in[1,\infty]$. We also prove that every graph admitting an $\S_p^d$-flow of rank at most two admits a nowhere-zero
$4$-flow, answering a question of Houdrouge et al. affirmatively. Finally, we construct an infinite family of graphs whose circular flow numbers approach $3$ but which admit no $\S_p^1$-flow for any $1<p<\infty$, disproving a conjecture of Li et al.

\end{abstract}

\section{Introduction}
All graphs considered in this paper are finite. If multi-edges are allowed, we use multigraph instead. Let $G$ be a graph with a fixed orientation $D$. For a vertex $v \in V(G)$, let $E_G(v)$ be the set of all edges incident with $v$, and let $E^+_D(v)$ and $E^-_D(v)$ denote the sets of edges leaving and entering $v$ in $D$, respectively. For a subset $X\subset V(G)$, let $\nabla_G(X)$ be the set of all edges incident with exactly one vertex of $X$. Let $d \geq 1$ be an integer. For $\mathbf{x} = \langle x_1,\ldots,x_{d+1}\rangle \in \mathbb{R}^{d+1}$, the $p$-norm of $\mathbf{x}$ is defined by
\[
\|\mathbf{x}\|_p = \left(\sum_{i=1}^{d+1} |x_i|^p\right)^{1/p}
\quad \mbox{for } p \in [1,\infty), \qquad
\|\mathbf{x}\|_\infty = \max_{1\le i\le d+1}|x_i|.
\]

For $p \in [1,\infty]$, let
\[
\S_p^d=\{\mathbf{x}\in\mathbb{R}^{d+1}:\|\mathbf{x}\|_p=1\}
\]
denote the unit sphere with respect to the $p$-norm.
For the case $p=2$, we use standard notation $\S^d$ instead of $\mathbb{S}_2^d$.

\begin{definition}
Let $\Omega\subseteq\mathbb{R}^d$, and let $G$ be a graph with an
orientation $D$. For a vector assignment $\bm f:E(G)\to\mathbb{R}^d$, define
the \emph{boundary} of $\bm f$ at a vertex $v$ by
\[
\partial_D \bm f(v):=
\sum_{e\in E_D^+(v)}\bm f(e)-\sum_{e\in E_D^-(v)}\bm f(e).
\]
An ordered pair $(D,\bm f)$ is called a \emph{vector $\Omega$-flow} of $G$
if $\bm f:E(G)\to\Omega$ and
\[
\partial_D  \bm f(v)=\bm{0}
\]
for every vertex $v\in V(G)$.
\end{definition}

If there is no confusion, we omit the subscript $D$ and refer to a vector $\Omega$-flow simply as an \emph{$\Omega$-flow}. If $\Omega=\{\pm1,\dots,\pm(k-1)\}\subseteq\mathbb{R}$ for some integer $k\ge 2$, then an $\Omega$-flow is a classical \emph{nowhere-zero $k$-flow}.

Vector flows, a natural extension of integer flows, have attracted considerable attention in recent years. Their study has revealed interesting geometric properties of graphs that have largely been overlooked in previous research~\cite{houdrouge2026, mattiolo2024lower, Mattiolo2026}. The study of vector flow was initiated by Jain~\cite{Jain2007}, % from the study of $\S^2$-flow, introduced by Jain, 
as a potential approach to resolve the well-known Tutte's 5-flow conjecture~\cite{Tutte1954}. 
An interesting question in the study of vector flow is the following $\S^2$-flow conjecture due to Jain. 
%An important conjecture proposed Jain for $\S^2$-flow is stated as follows.
\begin{conjecture}[Jain~\cite{Jain2007}]\label{conj:Jain-first}
    Every bridgeless cubic graph admits an $\S^2$-flow.
\end{conjecture}

This conjecture remains open in general. Thomassen~\cite{THOMASSEN2014} proved that every $4$-edge-connected graph admits an $\S^2$-flow, and that every $6$-edge-connected graph admits an $\S^1$-flow. It is sufficient to prove the conjecture for all bridgeless cubic graphs. %An important first step is to construct such flows for particular classes of graphs. 
Mattiolo et al.~\cite{Mattiolo2026} gave a geometric construction of an $\S^2$-flow of the Petersen graph. Recently, Houdrouge et al.~\cite{houdrouge2026} showed that a cubic graph with an $\S^2$-flow if and only if it has an $\S^2$-immersion on the sphere, which allows them to show the existence of $\S^2$-flows for several classes of cubic graphs, including certain generalized Petersen graphs. Li et al.~\cite{li2026p} extended Jain's conjecture to arbitrary $p$-norms by conjecturing that every bridgeless cubic graph admits an $\S_p^2$-flow for every $p \in [1,\infty]$.

In this paper, we show that strong $H$-colorings preserve the existence of $\S_p^d$-flows. More precisely, let $G$ and $H$ be cubic graphs, and let $d \ge 2$ be an integer and $p \in [1,\infty]$. If $G$ admits a strong $H$-coloring and $H$ admits an $\S_p^d$-flow, then $G$ also admits an $\S_p^d$-flow. As a consequence, we show that all graphs with strong Petersen-coloring admit an $\S_p^d$-flow for every integer $d \ge 2$ and every $p \in [1,\infty]$.

%The studies of vector flow reveal deep geometry properties of graphs~\cite{houdrouge2026,mattiolo2024lower,Mattiolo2026}, which have been overlooked in previous research. 
%Recent work includes geometric characterizations of vector flows, generalizations to arbitrary $p$-norms, and progress on Jain's conjectures. See~\cite{GMRR2025,li2026p,Mattiolo-23,Ulyanov2026,wang2015} and the references therein. In this paper, we focus on $\S_p^d$-flows.

%An important motivation for studying unit vector flows comes from Tutte's $5$-flow conjecture~\cite{Tutte1954}, which, in its equivalent formulation for cubic graphs, states that every bridgeless cubic graph admits a nowhere-zero $5$-flow. In this direction, Jain~\cite{Jain2007} proposed the following conjecture concerning unit vector flows.

%Since $\S^2$ is the unit sphere in $\mathbb{R}^3$, Jain's conjecture suggests that three coordinates suffice in the Euclidean case. Bermond et al.~\cite{Bermond1983} showed that every bridgeless cubic graph admits a $7$-cycle $4$-cover, which implies that every such graph admits an $\S_p^6$-flow for every $p \in [1,\infty]$.

A particular effort has been made to understand the relationship between unit vector flows and nowhere-zero integer flows. 
Thomassen~\cite{THOMASSEN2014}  showed every graph admitting a nowhere-zero $3$-flow admits an $\S_2^1$-flow, and, for cubic graphs, every graph admitting an $\S^1$-flow also has a nowhere-zero $3$-flow. In general, a graph with an $\S^1$-flow may not have a nowhere-zero 3-flow. Li et al.~\cite{li2026p} showed that, for every $p \in [1,\infty]$, every graph admitting a nowhere-zero $3$-flow admits an $\S_p^1$-flow and every graph admitting a nowhere-zero $4$-flow admits an $\S_p^2$-flow. This leads to the question of which properties of a unit vector flow guarantee the existence of a nowhere-zero integer flow of a prescribed order. Wang et al.~\cite{wang2015} proved that every graph admitting an $\S^1$-flow of rank at most two admits a nowhere-zero $3$-flow. Recently, Houdrouge et al.~\cite{houdrouge2026} extended this approach to $\S^2$-flows. They proved that, under an additional parity assumption, every graph admitting an $\S^2$-flow of rank at most two admits a nowhere-zero $4$-flow. They further asked whether the rank condition alone suffices.
\begin{problem}[Houdrouge et al.~\cite{houdrouge2026}]
    Does every graph admitting an $\S^2$-flow of rank at most two admit a nowhere-zero $4$-flow?
\end{problem}

In this paper, we answer their question affirmatively. Moreover, our result holds for every $d \ge 1$ and every $p \in [1,\infty]$.

\begin{theorem}\label{thm:main-rank2}
    Let $d \ge 1$ be an integer and let $p \in [1,\infty]$.
    Every graph admitting an $\S_p^d$-flow of rank at most two also admits a nowhere-zero $4$-flow.
\end{theorem}

%For cubic graphs,  that the existence of an $\S^1$-flow is equivalent to the existence of a nowhere-zero $3$-flow, and that 

%The relationship between unit vector flows and integer flows has been extensively studied. Thomassen~\cite{THOMASSEN2014} showed  As mentioned above, the converse holds for cubic graphs, but it fails in general.  They proved that 

Li et al.~\cite{li2026p} also explored the relationship between unit vector flows and circular flows and proposed the following conjecture.
\begin{conjecture}[Li et al.~\cite{li2026p}]\label{conj:circular}
    There exists a strictly increasing function $f:[0,1]\to[2,+\infty]$ and a strictly decreasing function $g:[0,1]\to[1,2]$ such that, for every $\varepsilon \in [0,1]$, if a graph $G$ admits a circular $(3+\varepsilon)$-flow, then $G$ admits an $\S_p^1$-flow for all $p \ge f(\varepsilon)$ and for all $1\le p\le g(\varepsilon)$.
\end{conjecture}

In this paper, we construct an infinite family of graphs whose circular flow numbers approach $3$ and show that no graph in this family admits an $\S_p^1$-flow for any $1 < p < \infty$, which disproves Conjecture~\ref{conj:circular}.

The remainder of this paper is organized as follows. In Section~2, we study the relationship between $\S_p^d$-flows and strong $H$-colorings. In Section~3, we prove Theorem~\ref{thm:main-rank2} and discuss the relationship between $\S_p^d$-flows and nowhere-zero $3$-flows. In Section~4, we study $\S_p^1$-flows and circular $(3+\epsilon)$-flows and construct an infinite family of counterexamples to Conjecture~\ref{conj:circular}. %Finally, we present an open problem in Section~5.

%\textcolor{blue}{(LT: The remainder of this paper is organized as follows. In Section~2, we prove Theorem~\ref{thm:main-rank2} and discuss the relationship between $\S_p^d$-flows and nowhere-zero $3$-flows. In Section~3, we study $\S_p^1$-flows and circular $(3+\epsilon)$-flows and construct an infinite family of counterexamples to Conjecture~\ref{conj:circular}. Finally, we study the relationship between $\S_p^d$-flows and strong $H$-colorings in Section~4.)}

\section{$\S_p^d$-flows and $H$-colorings}
%In this section, we study the relationship between $H$-colorings and $\S_p^d$-flows.

Let $G$ be a cubic graph and $v$ be a vertex of $G$. %The set of edges incident with $v$ is denoted by $E_G(v)$. 
For a given cubic multigraph $H$, an \emph{$H$-coloring} of $G$ is a map $c: E(G) \rightarrow E(H)$ such that for every vertex $v \in V(G)$, there exists a vertex $w \in V(H)$ satisfying $c(E_G(v)) = E_H(w)$. %where $\partial_G(v)$ and $\partial_H(w)$ denote the sets of edges incident with $v$ in $G$ and $w$ in $H$, respectively. 
The $H$-coloring $c$ of $G$ induces an \emph{associated vertex map} $h : V(G) \to V(H)$ such that $h(v)=w$ if and only if %is the unique vertex of $H$ satisfying
\[c(E_G(v)) = E_H(w).\] Note that, the induced vertex map may not be a graph homomorphism even though $H$ is simple.
%For each $v \in V(G)$, let
%\[C_f(v) = \{f(e) : e \in \partial_G(v)\}.\]
An edge $uv \in E(G)$ is called \emph{poor} if $|c(E_G(u)) \cup c(E_G(v))| = 3$ and \emph{rich} if $|c(E_G(u)) \cup c(E_G(v))| = 5$. In particular, if $H$ is simple, $uv$ is poor if and only if $h(u) = h(v)$ and rich if and only if $h(u) \neq h(v)$.
%When $H$ is the Petersen graph, an $H$-coloring is called a \emph{Petersen coloring}. Jaeger~\cite{jaeger1985five} introduced this notion and proposed the following well-known conjecture.
%\begin{conjecture}[Petersen coloring conjecture~\cite{Jaeger-1988}]\label{conj:p10_coloring}
%    Every bridgeless cubic graph admits a Petersen coloring.
%\end{conjecture}
%The Petersen coloring conjecture implies several classical conjectures, including the $5$-cycle double cover (5CDC) conjecture, the Berge--Fulkerson conjecture, and the Alon--Tarsi shortest cycle cover conjecture. The first counterexamples to the Petersen coloring conjecture were recently reported in~\cite{NeuralReformist2026,putman2026}. Subsequently, Goedgebeur et al.~\cite{goedgebeur2026} gave a theoretical proof and constructed an infinite family of counterexamples.
An $H$-coloring $f$ is a \emph{strong $H$-coloring} if every edge of $G$ is either poor or rich and the set of poor edges forms an edge cut of $G$. It is known that $H$-coloring has connections to the nowhere-zero integer flows~\cite{jaeger1985five}. A cubic graph $G$ has a nowhere-zero 4-flow if and only if it has a strong $K_4$-coloring, and a cubic graph has a nowhere-zero 3-flow if and only if it has a strong $K_2^3$-coloring where $K_2^3$ is the graph with two vertices joined by three parallel edges (see \cite{DNR2006}). 
  
% $\partial_G(X)$ for some $X \subseteq V(G)$. 

Let $H$ be a graph with an $\S_p^d$-flow. A graph $G$ with an $H$-coloring may not have an $\S_p^d$-flow. For example, let $H$ be $K_{3,3}$, which has a nowhere-zero 3-flow and hence an $\S_2^1$-flow. The graph $K_4$ has an $K_{3,3}$-coloring, but $K_4$ does not have an $\S_2^1$-flow (see \cite{li2026p}). The graph $K_4$ does have an $\S_p^d$-flow for all $d\ge 2$ and $p\in [1,\infty]$. However, the following result shows that strong $H$-colorings preserve  $\S_p^d$-flows.

\begin{theorem}\label{thm:H-coloring}
Let $G$ and $H$ be two loopless cubic multigraphs such that $H$ has an $\S_p^d$-flow where $p\in [1,\infty]$ and $d\ge 1$ is an integer.  %let $d \ge 2$ be an integer, and let $p \in [1,\infty]$. If $G$ admits a strong $H$-coloring and $H$ admits an $\S_p^d$-flow, 
If $G$ has a strong $H$-coloring, then $G$ admits an $\S_p^d$-flow.
\end{theorem}
\begin{proof}
    Let $c : E(G) \rightarrow E(H)$ be a strong $H$-coloring of $G$, and let $h:V(G)\to V(H)$ be the associated vertex map of $c$ such that $c(E_G(v))=E_H(h(v))$.  %For each distinct set $c(E_G(v))$, choose a vertex of $H$ incident with precisely the edges in this set, and denote it by $h(v)$. Thus, \[f(\partial_G(v)) = \partial_H(h(v)).\]
In particular, an edge $uv\in E(G)$ of $G$ is poor if and only if $h(u) = h(v)$. Since $c$ is a strong $H$-coloring, there exists a set $X \subseteq V(G)$ such that $\nabla_G (X)=\{uv\in E(G): \ h(u)=h(v)\}$. 

Let $(D_H, \bm f)$ be an $\S_p^d$-flow of $H$. We construct an orientation $D_G$ of $G$ as follows: at each vertex $v\in V(G)\setminus X$, the edges incident with $v$ have the same orientations at $v$ as their images under $c$ have at $h(v)$ in $D_H$, and at each vertex $v\in X$, these orientations are reversed.  

To see that $D_G$ is a well-defined orientation of $G$, let $e=uv\in E(G)$. If $h(u)\ne h(v)$, then $c(e)$ joins $h(u)$ and $h(v)$, and either both $u$ and $v$ belong to $X$ or neither does. If $h(u)=h(v)$, then exactly one of $u$ and $v$ belongs to $X$. In either case, the orientations prescribed at the end-vertices of $e$ are consistent.

%Let $e = uv$ be a rich edge of $G$. Then $h(u) \neq h(v)$, and either both $u$ and $v$ belong to $X$ or neither does. If $u,v \notin X$, orient $e$ so that its direction agrees with that of $c(e)$ in $D_H$ under the map $h$. If $u,v \in X$, orient $e$ in the opposite direction. Next, let $e = uv$ be a poor edge with $u \notin X$ and $v \in X$. Then $h(u) = h(v)$. If $f(e)$ is directed away from $h(u)$ in $D_H$, orient $e$ from $u$ to $v$. Otherwise, orient $e$ from $v$ to $u$.

For every edge $e \in E(G)$, define $\bm f':E(G)\to \mathbb R^{d+1}$ such that
 \[\bm f'(e) = \bm f(c(e)).\] Then $\|\bm f'(e)\|_p = 1$ for every $e\in E(G)$. Let $\sigma(v)=1$ if $v\notin X$ and $\sigma(v)=-1$ otherwise. Since $c$ maps $E_G(v)$ bijectively on $E_H(h(v))$, it follows from the construction of $D_G$ that, for every $v\in V(G)$, 
\[\sum_{e\in E^+_{D_G}(v)}\bm f'(e) -\sum_{e\in E^-_{D_G}(v)}\bm f'(e) \qquad=\sigma(v)\left( \sum_{e\in E^+_{D_H}(h(v))}\bm f(e)-\sum_{e\in E^-_{D_H}(h(v))}\bm f(e) \right) \qquad=\bm 0.\]
Thus, $\bm f'$ satisfies the Kirchhoff's law at every vertex of $G$. Hence $(D_G,\bm f')$ is an $\S_p^d$-flow of $G$.   
%By construction, for each vertex $v \notin X$, the outgoing and incoming edges at $v$ in $D_G$ correspond under $f$ to the outgoing and incoming edges at $h(v)$ in $D_H$, respectively. For each vertex $v \in X$, these directions are reversed. Thus, we have
%\[
%	\sum_{e \in E^+_{D_G}(v)}\psi(e) - \sum_{e \in E^-_{D_G}(v)}\psi(e) = \left\{ \begin{array}{ll}
%		\displaystyle\sum_{e \in E^+_{D_H}(h(v))}\varphi(e) - \sum_{e \in E^-_{D_H}(h(v))}\varphi(e) = 0, & v \notin X, 
%		\\
%		\displaystyle\sum_{e \in E^-_{D_H}(h(v))}\varphi(e) - \sum_{e \in E^+_{D_H}(h(v))}\varphi(e) = 0, & v \in X. 
%	\end{array} \right.
%	\]
%Hence $\psi$ satisfies Kirchhoff's law at every vertex of $G$. Therefore, $(D_G,\psi)$ is an $\S_p^d$-flow of $G$. This completes the proof of the theorem.
\end{proof}

Since $K_2^3$ has an $S_p^1$-flow and $K_4$ has an $S_p^2$-flow, and every bipartite cubic graph has a strong $K_2^3$-coloring and every 3-edge-colorable cubic graph has a strong $K_4$-coloring (see \cite{DNR2006}). So the following result is a direct corollary of Theorem~\ref{thm:H-coloring}.  

\begin{corollary} [Li et al.~\cite{li2026p}]\label{cor:34-flow}
Let $G$ be a cubic graph and $p\in[1,\infty]$. Then 
\begin{enumerate}
\item[(i)] If $G$ is bipartite, then $G$ has an $\S_p^d$-flow for all integers $d\ge 1$.
\item[(ii)] If $G$ is 3-edge-colorable, then $G$ has an $\S_p^d$-flow for all integers $d\ge 2$.  
\end{enumerate}
\end{corollary}

Houdrouge et al.~\cite{houdrouge2026} proved that the Petersen graph has an $\S^2$-flow by proving the Petersen graph has an $\S^2$-immersion on the sphere. The following proposition shows that the Petersen graph has an $\S_p^d$-flow. 

\begin{proposition}\label{prop:petersen}
The Petersen graph admits an $\S_p^d$-flow for all $p \in [1,\infty]$ and $d \ge 2$.
\end{proposition}
\begin{proof}
Let $P$ denote the Petersen graph. It suffices to construct an $\S_p^2$-flow of $P$, since for every $d \ge 2$, adding $d-2$ zero components to each flow vector yields an $\S_p^d$-flow of $P$. 

First, assume that $1 < p < \infty$. Orient the edges of $P$ and assign vectors to them as shown in Figure~\ref{fig:petersen}. Let $D$ be the orientation of $P$ and $\bm f: E(P)\to \mathbb R^3$ be the vector assignment.
	\begin{figure}[!ht]
		\centering
		\begin{tikzpicture}
			[scale = 0.65, transform shape, x = 1.2 cm, y = 1.2 cm, 
			vertex/.style = {circle, fill = black, inner sep = 1.8pt},
			vertexlabel/.style = {font = \normalsize, inner sep = 2pt},
			vector/.style = {font = \small, fill = white, inner sep = 2.2pt},
			edge/.style = {line width = .7pt},
			directed/.style = {edge, postaction = {decorate}, decoration = {markings, mark = at position .57 with{\arrow{Stealth[length=2.1mm,width=1.5mm]}}}},
			crossing/.style={directed,preaction={draw=white,line width=3.3pt}}]
			
			\coordinate (v1) at (0, 5.2);
			\coordinate (v2) at (-4.5, -2.6);
			\coordinate (v3) at (4.5, -2.6);
			\coordinate (v4) at (0, 0);
			\coordinate (w12) at (-4.5, 2.6);
			\coordinate (w13) at (4.5, 2.6);
			\coordinate (w14) at (-2.2, 0);
			\coordinate (w23) at (0, -5.2);
			\coordinate (w24) at (1.1, -1.9);
			\coordinate (w34) at (1.1, 1.9);
			
			\draw[directed] (v1) --(w12);
			\draw[directed] (v1) --(w13);
			\draw[directed] (v1) --(w14);
			\draw[directed] (v2) --(w12);
			\draw[directed] (v2) --(w23);
			\draw[directed] (v2) --(w24);
			\draw[directed] (v3) --(w13);
			\draw[directed] (v3) --(w23);
			\draw[directed] (v3) --(w34);
			\draw[directed] (v4) --(w14);
			\draw[directed] (v4) --(w24);
			\draw[directed] (v4) --(w34);
			
			\draw[crossing] (w12) .. controls (-2.8, 3.6) and (-.1, 3.6) .. (w34);
			\draw[crossing] (w13) .. controls (4.6, .5) and (3.5, -1.8) .. (w24);
			\draw[crossing] (w23) .. controls (-1.0, -3.8) and (-2.7, -2.7) .. (w14);
			
			\path (v1) -- node[vector,sloped,above=3pt] {$\langle z,x,y \rangle$} (w12);
			\path (v1) -- node[vector,sloped,above=3pt] {$\langle y,z,x\rangle$} (w13);
			\path (v2) -- node[vector,left=4pt] {$\langle z,-x,-y\rangle$} (w12);
			\path (v3) -- node[vector,right=4pt] {$\langle -y,z,-x\rangle$} (w13);
			\path (v2) -- node[vector,sloped,below=3pt] {$\langle x,-y,-z\rangle$} (w23);
			\path (v3) -- node[vector,sloped,below=3pt] {$\langle -x,y,-z\rangle$} (w23);
			\path (v1) -- node[vector,pos=.20,right=3pt] {$\langle x,y,z\rangle$} (w14);
			\node[vector] at (-.70,-2.55) {$\langle y,-z,-x\rangle$};
			\path (v3) -- node[vector,pos=.18,sloped,below=3pt] {$\langle -z,x,-y\rangle$} (w34);
			\path (v4) -- node[vector,below=3pt] {$\langle -x,-y,z\rangle$} (w14);
			\path (v4) -- node[vector,pos=.50,sloped,above=3pt] {$\langle -y,-z,x\rangle$} (w24);
			\path (v4) -- node[vector,sloped,above=3pt] {$\langle -z,-x,y\rangle$} (w34);
			\node[vector] at (-1.45,3.52) {$\langle 1,0,0\rangle$};
			\node[vector] at (3.62,0.82) {$\langle 0,1,0\rangle$};
			\node[vector] at (-0.6,-3.49) {$\langle 0,0,-1\rangle$};
			
			\foreach \v in {v1,v2,v3,v4,w12,w13,w14,w23,w24,w34}
			\node[vertex] at (\v) {};
			\node[vertexlabel,above=4pt] at (v1) {$v_1$};
			\node[vertexlabel,below left=4pt] at (v2) {$v_2$};
			\node[vertexlabel,below right=4pt] at (v3) {$v_3$};
			\node[vertexlabel,right=4pt] at (v4) {$v_4$};
			\node[vertexlabel,above left=4pt] at (w12) {$w_{12}$};
			\node[vertexlabel,above right=4pt] at (w13) {$w_{13}$};
			\node[vertexlabel,left=4pt] at (w14) {$w_{14}$};
			\node[vertexlabel,below=4pt] at (w23) {$w_{23}$};
			\node[vertexlabel,below=4pt] at (w24) {$w_{24}$};
			\node[vertexlabel,above right=3pt] at (w34) {$w_{34}$};
		\end{tikzpicture}
		\caption{An $\S_p^2$-flow of the Petersen graph.}
		\label{fig:petersen}
	\end{figure}
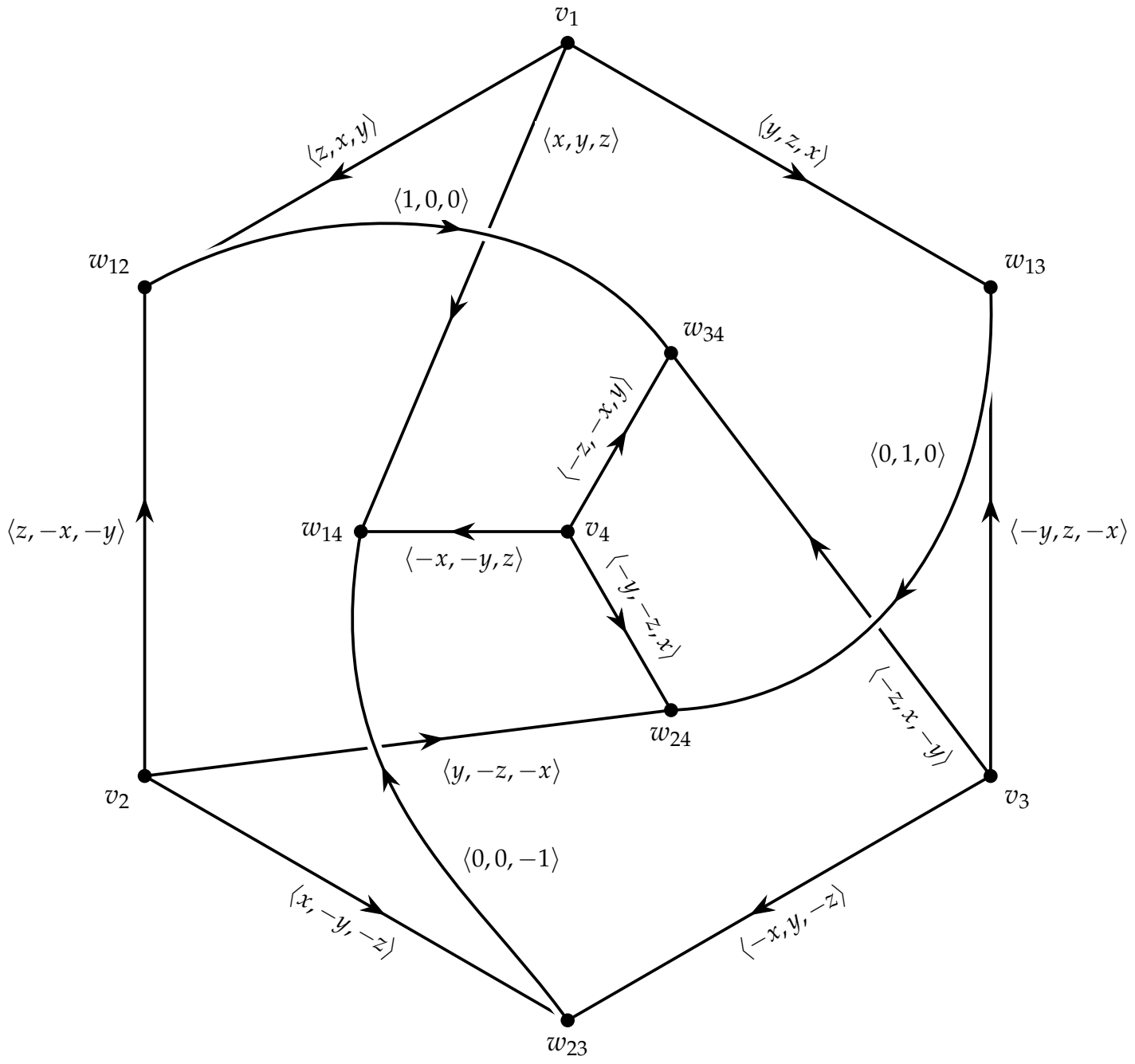

If $\bm f$ is a vector flow, then it needs to satisfy the Kirchhoff's law at each vertex. Therefore, $x,y,z$ satisfy the following equations:
    \[
    \left\{ \begin{array}{l}
        x+y+z=0,\\
        2z=1.
    \end{array} \right.
    \]
 Hence $z=\frac 1 2$ and $y=-x-\frac 1 2$. Moreover, each assigned vector needs to have unit $p$-norm, which implies
\[1=\sqrt[p]{|x|^p+|y|^p+|z|^p} = \sqrt[p]{|x|^p+|-x-\frac{1}{2}|^p+|\frac{1}{2}|^p}.\]
Thus
\begin{equation}\label{equ:flow}
|x|^p+|x+\frac{1}{2}|^p+|\frac{1}{2}|^p-1=0.
\end{equation}
For $x \in [0,\frac{1}{2}]$, equation~(\ref{equ:flow}) becomes
\[x^p+(x+\frac{1}{2})^p+(\frac{1}{2})^p-1=0.\]
Let $g(x)=x^p+(x+\frac{1}{2})^p+(\frac{1}{2})^p-1$. Since $1<p<\infty$, $g(0)=2^{1-p}-1<0$ and $g(\frac{1}{2})=2\cdot(\frac{1}{2})^p>0$. Note that $g$ is continuous on $[0,\frac{1}{2}]$. By the Intermediate Value Theorem, there exists an $x_0 \in (0,\frac{1}{2})$ such that $g(x_0)=0$. Let $y_0=-x_0-\frac{1}{2}$ and $z=\frac{1}{2}$. Then every assigned vector has unit $p$-norm. Thus, $(D,\bm f)$ is an $\S_p^2$-flow of $P$.

    For $p=1$, let $x=-\frac 1 2$ and then $( x, y, z)=( -\frac 1 2, 0, \frac 1 2 )$. For $p=\infty$, let $x=-1$ and then $( x, y, z)=(-1, \frac 1 2 , \frac 1 2 )$. In both cases, $(D,\bf f)$ is an $\S_p^2$-flow. Therefore, Petersen graph admits an $\S_p^d$-flow for all $p \in [1,\infty]$ and $d \ge 2$. This completes the proof.
\end{proof}

It follows directly from Theorem~\ref{thm:H-coloring} and Proposition~\ref{prop:petersen}

\begin{corollary}
Every graph $G$ with a strong Petersen-coloring has an $\S_p^d$-flow for every integer $d \ge 2$ and every $p \in [1,\infty]$.
\end{corollary}

Houdrouge et al.~\cite{houdrouge2026} also showed that certain generalized Petersen graphs admit $\S^2$-flows. Castagna and Prins~\cite{castagna1972} showed that a generalized Petersen graph except the Petersen graph is $3$-edge-colorable, and hence has an $\S_p^d$-flow for  all $p \in [1,\infty]$ and $d\ge 2$ by Corollary~\ref{cor:34-flow}. By Proposition~\ref{prop:petersen}, all generalized Petersen graphs admit $\S_p^d$-flow for all $p\in [1,\infty]$ and $d\ge 2$.

\section{$\S_p^d$-flows and integer flows} 
In this section, we study the relationship between $\S_p^d$-flows of small rank and nowhere-zero integer flows. We first introduce balanced vectors and the rank of a flow.

Let $( D,{\bm{f}} )$  be a vector $\S_p^{d}$-flow of a graph $G$ with flow values 
$\{{\bm{f}}(e): e\in E(G)\}=\{\pm {\bm \alpha}_{1}, \pm {\bm \alpha}_{2}, \ldots, \pm {\bm \alpha}_{b}\}$,  where the set $\{{\bm \alpha}_1, {\bm \alpha}_2, \ldots, {\bm \alpha}_b\}$ consists of $b$ pairwise linearly independent vectors of $\S^{1}$.
We may further assume $\{{\bm{f}}(e): e\in E(G)\}=\{{\bm \alpha}_1, {\bm \alpha}_2, \ldots, {\bm \alpha}_k \}$, otherwise we reverse the orientations of all edges with flow values $-{\bm \alpha_i}$ and negate their flow values. 
We call an edge ${\bm \alpha_{i}}$-edge of $G$ if this edge is assigned  vector flow ${\bm \alpha_{i}}$, and define the family of all ${\bm \alpha}_{i}$-edges by $E_{i}(G)=\{e\in E(G): {\bm{f}}(e)={\bm \alpha}_{i}\}$ for each $i=1,2,\ldots,b$.

\begin{definition}
Let $( D,{\bm{f}} )$  be an $\S_p^d$-flow of a graph $G$ and $\{{\bm \alpha}_1, \ldots, {\bm \alpha}_{b}\}$ be defined as above.
For each vertex $v \in V(G)$, denote $${\bm{\epsilon}}(v) = \langle \epsilon_1(v), \ldots, \epsilon_b(v)\rangle,$$ where
$\epsilon_i(v)= \epsilon^{+}_{i}(v)- \epsilon^{-}_i(v),~\epsilon^{+}_i(v) = |E^+(v)\cap E_{i}(G)|$, and $~ \epsilon^{-}_i(v) = |E^{-}(v)\cap E_{i}(G)|$ for each $i =1, 2,\ldots, b$.
The vector ${\bm{\epsilon}}(v)$ is called the balanced vector at vertex $v$.
A vertex $v$ is called trivial if ${\bm{\epsilon}}(v) = {\bm{0}}$, and is called unsplittable if, for each $i$, either $\epsilon^{+}_i(v)$ or $\epsilon^{-}_i(v)$ is zero.
The balanced equation of the vertex $v$ is defined as
\begin{equation}
\epsilon_1(v){\bm \alpha}_1+\epsilon_2(v){\bm \alpha}_2+\cdots +\epsilon_b(v){\bm \alpha}_{b}= {\bm{0}}.
\label{EQ: BE}
\end{equation}
Let $S({\bm{f}})$ denote  the linear subspace of $\mathbb{R}^{b}$ generated by all balanced vectors of $( D,{\bm{f}} )$  of $G$.
And the rank of the subspace $S({\bm{f}})$,  denoted by rank$({\bm{f}})$, is also called the rank of the $\S^1$-flow $\bm{f}$.
\end{definition}

We begin with nowhere-zero $3$-flows. In \cite{wang2015}, Wang et al. proved that every graph admitting an $\S^1$-flow of rank at most $2$ has a nowhere-zero $3$-flow. Their argument for rank at most $1$ can be easily extended to arbitrary $p$-norm.
\begin{lemma}[Wang et al.~\cite{wang2015}]
\label{thm:nzf-3}
	If a graph $G$ admits an $\S_p^1$-flow of rank at most $1$ with $p \in [1,\infty]$, then $G$ admits a nowhere-zero $3$-flow.
\end{lemma}
We first observe that the converse also holds for every $p \in [1, \infty]$. 

\begin{theorem}
\label{le:3-flow-s1}
Let $p \in [1,\infty]$. A graph $G$ admits a nowhere-zero $3$-flow if and only if it admits an $\S_p^1$-flow of rank at most $1$ with $p \in [1,\infty]$.
\end{theorem}

The following result due to Li et al. is needed to prove Theorem~\ref{le:3-flow-s1}.

\begin{lemma}[Li et al.~\cite{li2026p}] \label{lem:NZF-3}
	Let $G$ be a bridgeless graph and let $d \ge 2$ be an integer. Given any two nonzero linearly independent vectors $\mathbf u, \mathbf v \in \mathbb{R}^d$, then $G$ admits a nowhere-zero $3$-flow if and only if it admits a $\{\mathbf u, \mathbf v, \mathbf u + \mathbf v\}$-flow.
\end{lemma}

\medskip 
\noindent
\begin{proof}[Proof of Theorem~\ref{le:3-flow-s1}]
The sufficiency follows Lemma~\ref{thm:nzf-3}. To prove necessity, it is enough to  construct an $\S_p^1$-flow with rank at most $1$.  

Let $\mathbf u = \langle\frac{1}{2}, a\rangle$, $\mathbf v = \langle \frac{1}{2}, -a\rangle$ and 
	\[
	a =  \left\{ \begin{array}{ll}
		(1-\frac{1}{2^p})^{\frac{1}{p}}, &
		\mbox{ if } 1 \le p < \infty;
		\\
		1, &
		\mbox{ if } p = \infty.
	\end{array} \right.
	\]
Then $\mathbf u, \mathbf v, \mathbf u+\mathbf v \in \S_p^1$. 
Since $G$ admits a nowhere-zero $3$-flow,  $G$  admits a $\{\mathbf u, \mathbf v, \mathbf u + \mathbf v\}$-flow $(D, \bm f)$, which is an $\S_p^1$-flow. For each vertex $v$, let $\epsilon(v) = \langle \epsilon_1(v),  \epsilon_2(v), \epsilon_3(v)\rangle$ be its balanced vector. Then we have 
\[\epsilon_1(v)\mathbf u + \epsilon_2(v)\mathbf v + \epsilon_3(v)(\mathbf u +\mathbf v) = [\epsilon_1(v) + \epsilon_3(v)]\mathbf u + [\epsilon_2(v) + \epsilon_3(v)]\mathbf v = 0.\]
	Since $\mathbf u$ and $\mathbf v$ are linearly independent, it holds that 
	\[\epsilon_1(v)+\epsilon_3(v) = \epsilon_2(v)+\epsilon_3(v) = 0,\]
	and hence 
	\[\epsilon_1(v) = \epsilon_2(v) = -\epsilon_3(v).\]

Thus, $\epsilon(v) = k(1,1,-1)$ for some integer $k$. Therefore the rank of the $\S_p^1$-flow $(D,\bm f)$  is at most one. This completes the proof.
\end{proof}

We next consider  the relation of $\S_p^d$-flows and  nowhere-zero $4$-flows and prove  Theorem~\ref{thm:main-rank2} which asserts that   every graph admitting an $\S_p^2$-flow with rank at most two has a nowhere-zero 4-flow.
\begin{proof}[Proof of Theorem~\ref{thm:main-rank2}]
Let $G$ be a graph and let $(D,\bm f)$ be an $\S_p^2$-flow of
$G$ of rank at most $2$. It is known that a graph admits a
nowhere-zero $4$-flow if and only if it can be covered by two
even subgraphs. Thus, it suffices to find two even subgraphs
that cover all edges of $G$.

By reversing the orientations of some edges and negating their
flow values if necessary, we may assume that
\[
\{\bm f(e) : e \in E(G)\}
= \{\mathbf{v}_1, \mathbf{v}_2, \ldots, \mathbf{v}_b\},
\]
where $\mathbf{v}_i \neq -\mathbf{v}_j$ for all
$1 \leq i < j \leq b$.

Recall that for each vertex $v \in V(G)$, its balanced vector is
$\epsilon(v) = \langle\epsilon_1(v), \epsilon_2(v), \ldots,
\epsilon_b(v)\rangle$, where
$\epsilon_i(v) = |E^+_D(v) \cap E_i| - |E^-_D(v) \cap E_i|$
and $E_i = \{e \in E(G): \bm f(e) = \mathbf{v}_i\}$
for each $i \in [b]$. Note that $E_1,E_2,\ldots,E_b$
form a partition of $E(G)$. For each $i \in [b]$, let
$G_i = (V(G), E_i)$ be the spanning subgraph of $G$
with edge set $E_i$.

Let $A$ be the matrix whose column indexed by $v$ is
$\epsilon(v)^\top$, and let $A'$ be the matrix obtained from $A$
by reducing its entries modulo $2$. Then
\[
\operatorname{rank}_{\mathbb{Z}_2}(A')
\leq \operatorname{rank}_{\mathbb{R}}(A) \leq 2.
\]

For each $i \in [b]$, let $\bm r_i$ denote the $i$-th row of $A'$,
which corresponds to the vector $\mathbf{v}_i$.
Let $B \subseteq [b]$ be such that $\{\bm r_i : i \in B\}$
forms a basis of the row space of $A'$ over $\mathbb{Z}_2$.
Since $\operatorname{rank}_{\mathbb{Z}_2}(A') \leq 2$,
we have $|B| \leq 2$. Since $\sum_{i=1}^b \bm r_i$ belongs
to the row space of $A'$, it is a linear combination of
the basis vectors with coefficients in $\mathbb{Z}_2$.
Thus, there exists $I \subseteq B$ such that
\begin{equation*}
    \sum_{i=1}^b \bm r_i = \sum_{i \in I} \bm r_i.
\end{equation*}
Hence
\begin{equation}\label{sum0}
    \sum_{i \notin I} \bm r_i = \mathbf{0}.
\end{equation}

Thus, $G$ can be decomposed into two edge-disjoint spanning
subgraphs
\[
H = \left(V(G), \bigcup_{i\notin I}E_i\right)
\quad \mbox{and} \quad
F = \left(V(G), \bigcup_{i\in I}E_i\right).
\]

\begin{claim}
$H$ is an even subgraph.
\end{claim}
\begin{proof}
Note that for each $v \in V(G)$ and $i \in [b]$,
\begin{equation}\label{degree}
    \epsilon_i(v) \equiv \deg_{G_i}(v) \pmod{2},
\end{equation}
since
$$\epsilon_i(v)
= |E^+_D(v) \cap E_i| - |E^-_D(v) \cap E_i| \equiv |E^+_D(v) \cap E_i| + |E^-_D(v) \cap E_i| = \deg_{G_i}(v) \pmod{2}.$$

By (\ref{sum0}) and (\ref{degree}), we deduce that
\[
\deg_H(v)
= \sum_{i\notin I} \deg_{G_i}(v)
\equiv \sum_{i\notin I} \epsilon_i(v)
\equiv \sum_{i\notin I} (\bm r_i)_v
\equiv 0 \pmod{2}
\]
for each $v \in V(G)$. Thus $H$ is even.
\end{proof}

If $I = \emptyset$, then $F$ is an empty spanning subgraph
and hence is even. In this case, the result follows immediately.
Thus, we may assume that $I \neq \emptyset$, and hence
$1 \leq |I| \leq 2$. Since $E(H)\cup E(F) = E(G)$, it
remains to construct an even subgraph of $G$ containing $F$.

\begin{claim}
Let $W$ be the vertex set of a connected component of $H$.
Then the following hold.

(1) $|\nabla_G(W)|$ is even.

(2) $W$ contains an even number of vertices of odd degree in $F$.
\end{claim}
\begin{proof}
Since no edge of $H$ joins $W$ and $V(G)\setminus W$,
we have $\nabla_G(W) \subseteq E(F)$.
By Kirchhoff's law,
\[
\sum_{i\in I}
\bigl(|E_D^+(W)\cap E_i|-|E_D^-(W)\cap E_i|\bigr)
\mathbf{v}_i=\mathbf{0}.
\]
Since $|I|\leq 2$ and $\mathbf{v}_i\neq\pm\mathbf{v}_j$
for distinct $i,j\in I$, the unit vectors
$\{\mathbf{v}_i:i\in I\}$ are linearly independent.
Hence
$
|E_D^+(W)\cap E_i|=|E_D^-(W)\cap E_i|
$
for each $i\in I$. Therefore,
$
|\nabla_G(W)|=2|E_D^+(W)|
$
is even. This proves (1).

Let $T_W$ be the set of vertices in $W$ of odd degree in $F$.
By the handshaking lemma,
\[
\sum_{v\in W} \deg_F(v)
= 2|E(F[W])| + |\nabla_F(W)|
= 2|E(F[W])| + |\nabla_G(W)|,
\]
where the second equality holds since every edge leaving $W$
belongs to $F$. Thus, by (1),
\[
|T_W| \equiv \sum_{v\in W} \deg_F(v)
\equiv |\nabla_G(W)| \equiv 0 \pmod{2}.
\]
This proves (2).
\end{proof}

\noindent
{\bf Extending $F$ to an even subgraph of $G$.}~
For each vertex set $W$ of a connected component of $H$,
let $T_W = \{v_1,v_2,\ldots,v_{2m}\}$. Since $H[W]$ is
connected, for each $i \in [m]$, choose a path $P_i$ in
$H[W]$ joining $v_{2i-1}$ and $v_{2i}$. Let
\[
E'_W = E(P_1) \triangle E(P_2) \triangle \cdots
\triangle E(P_m),
\]
where $E'_W=\emptyset$ if $T_W=\emptyset$. Then the
odd-degree vertices of $(V(G), E'_W)$ are precisely the
vertices in $T_W$. Let
\[
E' = \bigcup_{W} E'_W,
\]
where the union is taken over the vertex sets of all connected
components of $H$, and set $G' = (V(G),E')$.
Define a spanning subgraph
\[
K = (V(G), E(F) \cup E').
\]
Since $E' \subseteq E(H)$ and $E(H) \cap E(F) = \emptyset$,
we have
\[
\deg_K(v) = \deg_F(v) + \deg_{G'}(v)
\equiv 0 \pmod{2}
\]
for every $v \in V(G)$. Thus $K$ is even. Therefore, $K$
and $H$ are two even subgraphs that cover $G$.
This completes the proof of the theorem.
\end{proof}

\section{$\S_p^1$-flows and circular flows}

Let $r \ge 2$ be a real number. A circular $r$-flow of a graph $G$ is a flow $\varphi: E(G) \rightarrow \mathbb{R}$ such that $1 \le |\varphi (e)| \le r-1$ for all $e \in E(G)$. The circular flow number $\phi_c(G)$ of $G$ is the least real number $r$ such that $G$ admits a circular $r$-flow. We know that a graph $G$ with a nowhere-zero 3-flow has an $\S_p^1$-flow and a graph $G$ with a nowhere-zero 4-flow has an $\S_p^2$-flow. It is interesting to ask, if a graph with a circular flow strictly between 3 and 4, does it have an $\S_p^1$-flow or $\S_p^2$-flow? Li et al.'s conjecture suggests that, with respect to the existence of $S_p^1$-flows, graphs with circular flow number strictly between $3$ and $4$ share certain properties with graphs admitting nowhere-zero $3$-flows. More precisely, the closer the circular flow number is to $3$, the wider the range of $p$ for which the existence of an $S_p^1$-flow is guaranteed. We recall Conjecture~\ref{conj:circular} here. 
%which concerns the existence of $\S_p^1$-flows in graphs admitting a circular $(3+\epsilon)$-flow.

\par\medskip
\noindent\textbf{Conjecture~\ref{conj:circular}}
(Li et al.~\cite{li2026p}).
\textit{There exists a strictly increasing function
$f:[0,1]\rightarrow [2,+\infty]$ and a strictly decreasing
function $g:[0,1]\rightarrow [1,2]$ such that, for every
$\varepsilon \in [0,1]$, if a graph $G$ admits a circular
$(3+\varepsilon)$-flow, then $G$ admits an $\S_p^1$-flow for all $p \ge f(\epsilon)$ and for all $1\le p\le g(\epsilon)$.
%\[
%\phi_{2,p}(G) = 2 \quad\mbox{for all }p \ge f(\varepsilon)
%\mbox{ and for all }1\le p\le g(\varepsilon).
%\]
}
\par
\medskip

In the following, we construct an infinite family of counterexamples to Conjecture~\ref{conj:circular}. %by presenting an infinite family of counterexamples.
An \emph{alternating double wheel}, denoted by $AW_{2n}$,
consists of a cycle $C_{2n} = a_1b_1a_2b_2\ldots a_nb_n$
on $2n$ vertices and two additional vertices $x$ and $y$,
called the centers, such that $x$ is adjacent to
$a_1,\ldots,a_n$ and $y$ is adjacent to $b_1,\ldots,b_n$.

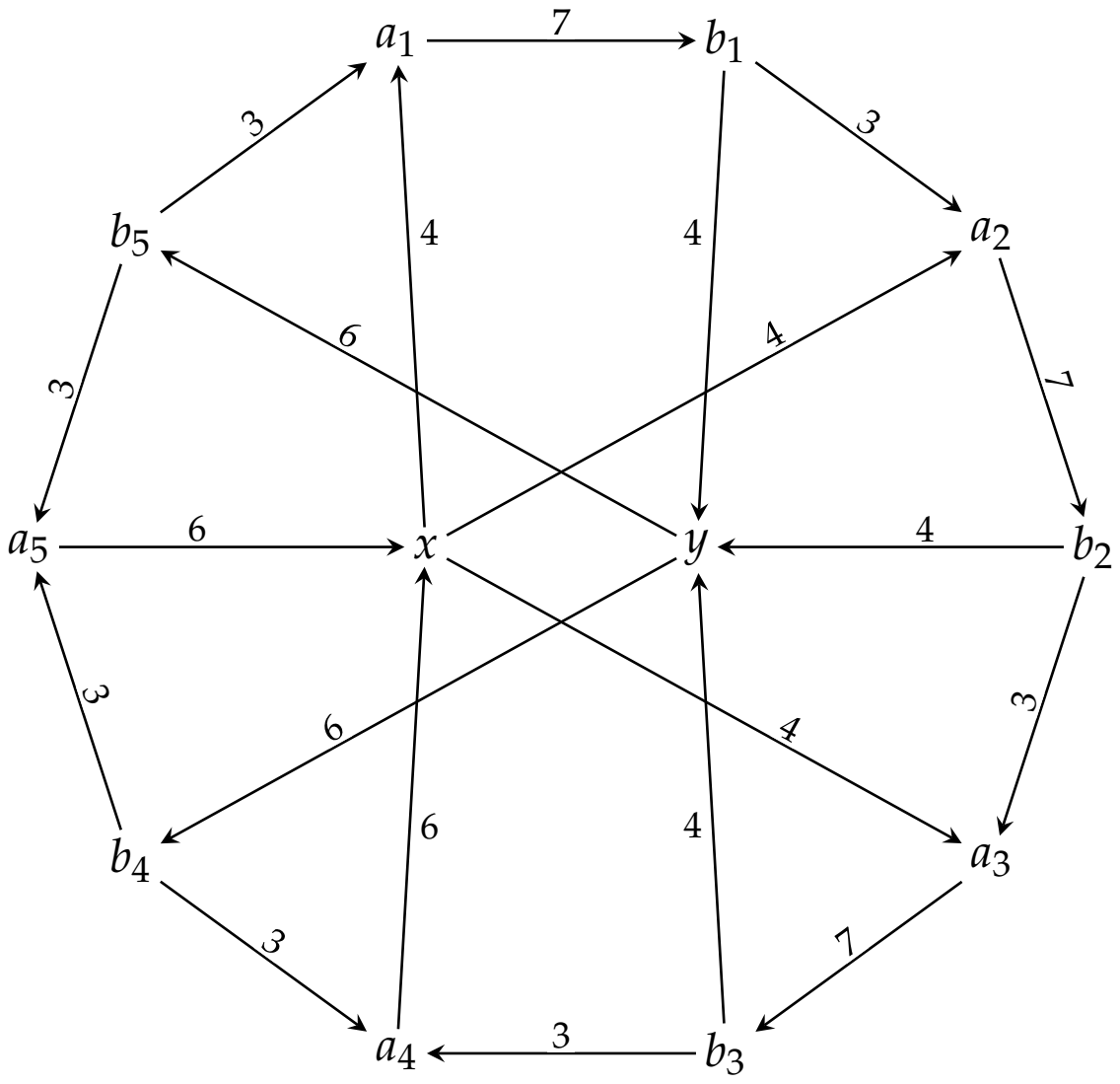
\begin{figure}[!htp]
	\centering
	\begin{tikzpicture}[
		scale = 1.4,
		every node/.style={font=\small,inner sep=1.3pt},
		line width=0.5pt,
		>=stealth,
		flowlabel/.style={font=\scriptsize, fill=white, inner sep=0.8pt}
		]
		\node (a1) at (108:2.55) {$a_1$};
		\node (b1) at (72:2.55) {$b_1$};
		\node (a2) at (36:2.55) {$a_2$};
		\node (b2) at (0:2.55) {$b_2$};
		\node (a3) at (-36:2.55) {$a_3$};
		\node (b3) at (-72:2.55) {$b_3$};
		\node (a4) at (-108:2.55) {$a_4$};
		\node (b4) at (-144:2.55) {$b_4$};
		\node (a5) at (180:2.55) {$a_5$};
		\node (b5) at (144:2.55) {$b_5$};
		\node (x) at (-0.65,0) {$x$};
		\node (y) at (0.65,0) {$y$};
		\foreach \u/\v in 
		{5/1, 1/2, 2/3, 3/4, 4/5}{
			\draw[->] (b\u) -- node[flowlabel,midway,sloped,above] {$3$} (a\v);
		}
		\draw[->] (x) -- node[flowlabel, pos = 0.6, above, xshift=4pt] {$4$} (a1);
		
		\foreach \i in {2,3}{
			\draw[->] (x) -- node[flowlabel,pos=0.65, sloped,above]
			{$4$} (a\i);
		}
		
		\foreach \i in {1,2,3}{
			\draw[->] (a\i) -- node[flowlabel,pos=0.5,sloped,above] {$7$} (b\i);
		}
		
		\foreach \i in {1,3}{  
			\draw[->] (b\i) -- node[flowlabel,pos=0.4,above, xshift=-4pt] {$4$} (y);
		}
		
		\draw[->] (b2) -- node[flowlabel, pos = 0.4, above] {$4$} (y);
		
		\draw[->] (a4) -- node[flowlabel, pos = 0.4, above, xshift=4pt] {$6$} (x);
		
		\draw[->] (a5) -- node[flowlabel, pos = 0.4, sloped, above] {$6$} (x);
		
		\foreach \i in {4, 5}{
			
			\draw[->] (b\i) -- node[flowlabel,pos=0.5,sloped,above] {$3$} (a\i);
			
			\draw[->] (y) -- node[flowlabel,pos=0.65,sloped,above] {$6$} (b\i);       
		}
	\end{tikzpicture}
	\caption{An integer flow of $AW_{10}$ that yields a circular
$(3+\frac{1}{3})$-flow upon division by $3$, corresponding
to $k=1$ in Theorem~\ref{thm:circular flow}.}
\end{figure}

We have the following property for alternating double wheels. 

\begin{theorem}\label{thm:circular flow}
Let $k \ge 1$ be an integer, and let $AW_{6k+4}$ be the
alternating double wheel on $6k+6$ vertices. Then the
following hold.
\begin{enumerate}
    \item[(i)] $AW_{6k+4}$ admits a circular
    $(3 + \frac{1}{2k+1})$-flow;
    \item[(ii)] $AW_{6k+4}$ admits no $\S_p^1$-flow for any
    $1 < p < \infty$.
\end{enumerate}
\end{theorem}

The following two lemmas are needed in the proof of  (ii) of Theorem~\ref{thm:circular flow}.

\begin{lemma}[Luo et al.~\cite{YE-26}]\label{lem:ye}
Let $n \ge 3$. The alternating double wheel $AW_{2n}$ admits
a nowhere-zero $3$-flow if and only if $3 \mid n$.
\end{lemma}

\begin{lemma}\label{le:hex}
Let $1<p<\infty$. The following statements hold.
\begin{enumerate}
\item[(i)] For every $\mathbf{u}\in S_p^1$, there exists
a unique unordered pair
$\{\mathbf{v},\mathbf{w}\}\subseteq S_p^1$ such that
$
\mathbf{u}+\mathbf{v}+\mathbf{w}=\mathbf{0}.
$
Define
$
\Gamma (\mathbf{u}):=\{\pm\mathbf{u},\pm\mathbf{v},\pm\mathbf{w}\}.
$

\item[(ii)] If $\mathbf{u},\mathbf{v},\mathbf{w}\in S_p^1$
satisfy
$
s_1\mathbf{u}+s_2\mathbf{v}+s_3\mathbf{w}=\mathbf{0}
$
for some $s_1,s_2,s_3\in\{-1,1\}$, then any two of
$\mathbf{u},\mathbf{v},\mathbf{w}$ are linearly independent
and
\[
\Gamma (\mathbf{u})=\Gamma (\mathbf{v})=\Gamma (\mathbf{w})
=\{\pm\mathbf{u},\pm\mathbf{v},\pm\mathbf{w}\}.
\]
\end{enumerate}
\end{lemma}

\begin{proof}
(i) Fix $\mathbf{u}\in S_p^1$. For $0\leq\theta\leq 2\pi$, let
\[
A_\theta=
\begin{bmatrix}
\cos\theta & \sin\theta\\
-\sin\theta & \cos\theta
\end{bmatrix},
\qquad
\mathbf{v}(\theta)
=-\frac{A_\theta\mathbf{u}}{\|A_\theta\mathbf{u}\|_p}.
\]
Then $-\mathbf{v}(\theta)$ moves clockwise along $\S_p^1$,
starting at $\mathbf{u}$. Define
$
g(\theta)=\|\mathbf{u}+\mathbf{v}(\theta)\|_p.
$
Clearly, $f$ is continuous and
$
g(0)=g(2\pi)=0 \quad\text{and}\quad g(\pi)=2.
$
By the Intermediate Value Theorem, the equation $g(\theta)=1$
has at least one solution in each of the intervals $(0,\pi)$
and $(\pi,2\pi)$.

We claim that there is at most one solution in each of these
two intervals. Let $B$ be the closed unit ball of $\ell_p^2$.
Since $1<p<\infty$, $B$ is strictly convex.
Suppose that $\mathbf{x},\mathbf{y}\in S_p^1$ lie in the same
open half-plane bounded by the line through $\mathbf{0}$ and
$\mathbf{u}$ and satisfy
\[
\|\mathbf{u}+\mathbf{x}\|_p
=\|\mathbf{u}+\mathbf{y}\|_p=1.
\]
Then $[\mathbf{x},\mathbf{x}+\mathbf{u}]$ and
$[\mathbf{y},\mathbf{y}+\mathbf{u}]$ are parallel chords of
$B$ of the same length.
Suppose that $\mathbf{x}\neq\mathbf{y}$.
By strict convexity, these two chords lie on distinct parallel
lines. Without loss of generality, assume that the line
containing the first chord is closer to the origin.
By the central symmetry of $B$, the segment
$
[-\mathbf{y}-\mathbf{u},-\mathbf{y}]
$
is also a chord of $B$ of the same length.
Hence the line containing the first chord lies strictly between
the lines containing the latter two chords.
By strict convexity, its intersection with $B$ is a chord
strictly longer than $[\mathbf{y},\mathbf{y}+\mathbf{u}]$,
a contradiction. This proves the claim.

Thus, there are exactly two unit vectors $\mathbf{v}$ and
$\mathbf{w}$ such that
$
\|\mathbf{u}+\mathbf{v}\|_p
=\|\mathbf{u}+\mathbf{w}\|_p=1.
$

Since
$
\|-\mathbf{u}-\mathbf{v}\|_p=
\|\mathbf{u}+(-\mathbf{u}-\mathbf{v})\|_p=1
$
and $-\mathbf{u}-\mathbf{v}\neq\mathbf{v}$, we have
$\mathbf{w}=-\mathbf{u}-\mathbf{v}$.
Consequently, $\{\mathbf{v},\mathbf{w}\}$ is the unique
unordered pair of unit vectors satisfying
$
\mathbf{u}+\mathbf{v}+\mathbf{w}=\mathbf{0}.
$

\medskip \noindent
(ii) Suppose that
$
s_1\mathbf{u}+s_2\mathbf{v}+s_3\mathbf{w}=\mathbf{0}
$
for some $s_1,s_2,s_3\in\{-1,1\}$.
Multiplying both sides by $s_1$, we obtain
$
\mathbf{u}+s_1s_2\mathbf{v}+s_1s_3\mathbf{w}=\mathbf{0}.
$
By (i) and the definition of $\Gamma $, we have
$
\Gamma (\mathbf{u})
=\{\pm\mathbf{u},\pm\mathbf{v},\pm\mathbf{w}\}.
$
By symmetry,
$
\Gamma (\mathbf{u})=\Gamma (\mathbf{v})=\Gamma (\mathbf{w}).
$

Finally, suppose that $\mathbf{u}$ and $\mathbf{v}$ are
linearly dependent. Since both are unit vectors,
$\mathbf{v}=\pm\mathbf{u}$. It follows that
$
1=\|s_3\mathbf{w}\|_p
=\|s_1\mathbf{u}+s_2\mathbf{v}\|_p\in\{0,2\},
$
a contradiction. So $\mathbf u$ and $\mathbf v$ are linearly independent. By symmetry, any two of
$\mathbf{u},\mathbf{v},\mathbf{w}$ are linearly independent.
\end{proof}

\begin{proof}[Proof of Theorem~\ref{thm:circular flow}]

\medskip \noindent
(i) We construct an integer flow $\varphi$ such that
$\varphi(e) \in \{2k+1, 2k+2, 4k+2, 4k+3\}$ for every
$e \in E(AW_{6k+4})$. Orient the edges of $AW_{6k+4}$
and assign flow values to them as follows, where the indices
are taken modulo $3k+2$.

\begin{itemize}
    \item For each $i \in \{1,2,\ldots,3k+2\}$, direct
    the edge $b_{i-1}a_i$ from $b_{i-1}$ to $a_i$ and
    assign $\varphi(b_{i-1}a_i) = 2k+1$;

    \item For $1 \le i \le 2k+1$, let
    \[
    x \rightarrow a_i \mbox{ with }\varphi(xa_i)=2k+2,
    \quad
    a_i \rightarrow b_i \mbox{ with }\varphi(a_ib_i)=4k+3,
    \quad
    b_i \rightarrow y \mbox{ with }\varphi(b_iy)=2k+2;
    \]

    \item For $2k+2 \le i \le 3k+2$, let
    \[
    a_i \rightarrow x \mbox{ with }\varphi(a_ix)=4k+2,
    \quad
    b_i \rightarrow a_i \mbox{ with }\varphi(b_ia_i)=2k+1,
    \quad
    y \rightarrow b_i \mbox{ with }\varphi(yb_i)=4k+2.
    \]
\end{itemize}
Then $\varphi$ satisfies Kirchhoff's law
at every vertex. Thus, $\frac{1}{2k+1}\varphi$ is a circular
$(3+\frac{1}{2k+1})$-flow of $AW_{6k+4}$. This proves (i).

\medskip \noindent
(ii) Suppose to the contrary that $AW_{6k+4}$ admits an
$\S_p^1$-flow $(D,\bm f)$ for some $1<p<\infty$.
Since every vertex other than $x$ and $y$ has degree $3$,
and these vertices induce a cycle of length $6k+4$, it follows
from (ii) of Lemma~\ref{le:hex} that $\Gamma (\bm f(e))$ is the same
for all edges $e$ of $AW_{6k+4}$. Denote this common set by
\[
\Gamma (\bm f(e))=\{\pm \mathbf u,\pm \mathbf v,\pm (\mathbf u+\mathbf v)\},
\]
where $\mathbf u$ and $\mathbf v$ are linearly independent.
By reversing the orientations of some edges and negating
their flow values if necessary, we may assume that
$\bm f(e)\in\{\mathbf u,\mathbf v,\mathbf u+\mathbf v\}$ for all edges $e$.
Then, by Lemma~\ref{lem:NZF-3}, $AW_{6k+4}$ admits a
nowhere-zero $3$-flow. This contradicts Lemma~\ref{lem:ye},
since $3\nmid (3k+2)$. This completes the proof of the theorem.
\end{proof}

To see that Theorem~\ref{thm:circular flow} disproves
Conjecture~\ref{conj:circular}, let
$\varepsilon=\frac{1}{2k+1}<1$.
Since $g$ is strictly decreasing, we have
$g(\varepsilon)>g(1)\ge 1$.
Thus, by Theorem~\ref{thm:circular flow}(1), the conjecture
would imply that $AW_{6k+4}$ admits an $\S_p^1$-flow for every
$1<p\le g(\varepsilon)$, contradicting (ii) of
Theorem~\ref{thm:circular flow}. 

\medskip

\noindent{\bf Remark.}  Even though Conjecture~\ref{conj:circular} fails in general, it is interesting to explore the structure properties of graphs with circular flow value strictly between 3 and 4, which have an $\S_p^1$-flow for all $p\in [1,\infty]$. 

%Let $G$ be the graph obtained from two copies of $K_4$ by identifying one edge of them. Thomassen~\cite{THOMASSEN2014} noted that the graph $G$ is the dual of a unit distance graph and hence has an $\S^1$-flow. The circular flow value of $G$ is $\phi_c(G)=7/2$. We notice that $G$ also has an $\S_p^1$-flow for all $p\in [1,\infty]$. It is interesting to explore the structure properties of graphs with circular flow value strictly between 3 and 4 having an $\S_p^1$-flow for all $p\in [1,\infty]$.  

%\section{Concluding remarks}
%\footnote{Is it needed? RL}
%%textcolor{blue}{(LT: I think we can just remove this section.)}
%One of the main motivations for studying unit vector flows is their connections with nowhere-zero integer flows. Our main result shows that every graph admitting an $\S_p^d$-flow of rank at most $2$ admits a nowhere-zero $4$-flow. It is natural to ask whether a similar connection can be established without the restriction on the rank. We therefore propose the following question.
%\begin{problem}
%	Does every graph admitting an $\S^2$-flow also admits a nowhere-zero $5$-flow?
%\end{problem}

%If the above problem were true, this together with Jain's $\S^2$-flow conjecture would imply Tutte's $5$-flow conjecture.

\bigskip
\bigskip
\noindent{\large\bf Declaration of AI Use}

\noindent ChatGPT provided an initial proof of (i) of Lemma~4.3 that relied on Minkowski spaces. Drawing on the ideas in that proof, the authors developed the direct proof presented here, which avoids the use of Minkowski spaces.
\bigskip

\noindent{\large\bf Acknowledgment}

\noindent Rong Luo is partially supported by a grant from  Simons Foundation (No. 839830).

%The authors declare that no funds, grants, or other support were received during the preparation of this manuscript.

\bigskip
\noindent{\large \bf Conflicts of Interest}

\noindent The authors declare no conflicts of interest.

\bigskip
\noindent{\large \bf Data Availability Statement}

\noindent Data sharing is not applicable to this article as no new data were created or analyzed in this study.


\begin{thebibliography}{99}
\setlength\itemsep{-0.1cm}

\bibitem{Bermond1983}
J.-C.~Bermond, B.~Jackson, and F.~Jaeger,
\emph{Shortest coverings of graphs with cycles},
\JCTB{} \textbf{35} (1983), 297--308.

\bibitem{castagna1972}
F.~Castagna and G.~Prins,
\emph{Every generalized Petersen graph has a Tait coloring}.
Pacific J. Math. \textbf{40} (1972), 53--58.

\bibitem{DNR2006}
M. DeVos, J. Ne\v{s}et\v{r}il, and A. Raspaud,
On edge-maps whose inverse preserves flows or tensions,
in \emph{Graph Theory in Paris: Proceedings of a Conference
in Memory of Claude Berge}, Trends in Mathematics, Birkh\"auser, Basel, (2006),
109--138.


\bibitem{GMRR2025}
L.~Gáborik, S.~Kurz, G.~Mazzuoccolo, J.~Rajník, and F.~Rieg,
\emph{Manhattan and Chebyshev flows}, (2025) arXiv:2510.22234, 2025.


%\bibitem{goedgebeur2026}
%J.~Goedgebeur, J.~Jooken, 
%E.~M\'{a}\v{c}ajov\'{a}, D.~Mattiolo, 
%G.~Mazzuoccolo, and N.~Ulyanov,
%\emph{Disproving the Petersen coloring conjecture: Theoretical analysis and an infinite family of coun-terexamples}, arXiv preprint arXiv:2608.10028, 2026.

\bibitem{houdrouge2026}
H.~Houdrouge, B.~Miraftab, and P.~Morin,
\emph{$2$-dimensional unit vector flows}, (2026) arXiv:2602.21526, 2026.

\bibitem{jaeger1985five}
F.~Jaeger,
\emph{On five-edge-colorings of cubic graphs and nowhere-zero flow problems},
\ARS{} \textbf{20-B} (1985), 229--244.

\bibitem{Jaeger-1988}
F.~Jaeger,
\emph{Nowhere-zero flow problems},
in \emph{Selected Topics in Graph Theory},
Vol.~3,
L.~W.~Beineke and R.~J.~Wilson (eds.),
Academic Press, 1988, pp.~71--95.

\bibitem{Jain2007}
K.~Jain,
\emph{Unit vector flows},
Open Problem Garden (2007).
Available at \url{https://openproblemgarden.org/op/unit_vector_flows}.

\bibitem{li2026p}
C.~Li, J.~Li, R.~Luo, and B.~Su,
\emph{High-dimensional $p$-normed flows}, (2026) 
 arXiv:2601.12036, 2026.

\bibitem{YE-26}
R.~Luo, Y.~Ma, D.~C.~Stephens, and D.~Ye,
\emph{Integer flows on cyclic covers of graphs}, (2026)
 arXiv:2610.29125, 2026.

\bibitem{Mattiolo-23}
D.~Mattiolo, G.~Mazzuoccolo, J.~Rajn\'{i}k, and G.~Tabarelli,
\emph{On $d$-dimensional nowhere-zero $r$-flows on a graph},
\EJC{} \textbf{9} (2023), 101.

\bibitem{mattiolo2024lower}
D.~Mattiolo, G.~Mazzuoccolo, J.~Rajník, and G.~Tabarelli,
\emph{A lower bound for the complex flow number of a graph: A geometric approach},
J. Graph Theory \textbf{106} (2024), 239--256.

\bibitem{Mattiolo2026}
D.~Mattiolo, G.~Mazzuoccolo, J.~Rajn\'{i}k, and G.~Tabarelli,
\emph{Geometric description of $d$-dimensional flows of a graph},
\AUS{} \textbf{94} (2026), 376--384.

%\bibitem{NeuralReformist2026}
%NeuralReformist,
%\emph{A counterexample to the Petersen coloring conjecture}, post on X, July 2026.
%Available at \url{https://x.com/NeuralReformist/status/2080369979388805555}.

%\bibitem{putman2026}
%B.~Putman,
%\emph{A $112$-vertex counterexample to the Petersen coloring conjecture},
%arXiv preprint arXiv:2608.10012, 2026.

\bibitem{THOMASSEN2014}
C.~Thomassen,
\emph{Group flow, complex flow, unit vector flow, and the $(2+\varepsilon)$-flow conjecture},
\JCTB{} \textbf{108} (2014), 81--91.

\bibitem{Tutte1954}
W.~T.~Tutte,
\emph{A contribution to the theory of chromatic polynomials},
\CJM{} \textbf{6} (1954), 80--91.

%\bibitem{Ulyanov2026}
%N.~Ulyanov,
%\emph{Graph Puzzles II.1: Counterexamples to Jain's Second Unit Vector Flows Conjecture},arXiv preprint arXiv:2603.23328, 2026.

\bibitem{wang2015}
Y.~Wang, J.~Cheng, R.~Luo, and C.-Q.~Zhang,
\emph{Vector flows and integer flows},
\SIAMDM{} \textbf{29} (2015), 2166--2178.
\end{thebibliography}
\end{document}